\documentclass[12pt]{amsart}

\usepackage{amsmath,amssymb,amsthm,mathtools}
\usepackage[T1]{fontenc}
\usepackage{lmodern,microtype}
\usepackage[hidelinks]{hyperref}
\hypersetup{
  pdftitle={The Kobayashi--Royden metric near non-pseudoconvex boundary points},
  pdfauthor={Nikolai Nikolov, Ahmed Yekta \"Okten, Pascal J. Thomas}
}

\newtheorem{theorem}{Theorem}
\newtheorem{lemma}[theorem]{Lemma}
\newtheorem{proposition}[theorem]{Proposition}

\newcommand{\D}{\mathbb D}
\newcommand{\C}{\mathbb C}
\newcommand{\R}{\mathbb R}
\newcommand{\cT}{T^{\C}}
\newcommand{\Ree}{\operatorname{Re}}
\newcommand{\Ime}{\operatorname{Im}}
\newcommand{\cL}{\mathcal L}
\newcommand{\dist}{\operatorname{dist}}
\newcommand{\Q}{\mathcal Q}

\title[The Kobayashi--Royden metric near non-pseudoconvex points]
{The Kobayashi--Royden metric near non-pseudoconvex boundary points}

\author{Nikolai Nikolov}
\address{N. Nikolov\\Institute of Mathematics and Informatics\\Bulgarian Academy
  of Sciences\\Acad. G. Bonchev 8, 1113 Sofia, Bulgaria
  \vspace{1mm}
  \newline Faculty of Information Sciences\\
  State University of Library Studies and Information Technologies\\
  Shipchenski prohod 69A, 1574 Sofia, Bulgaria}
\email{nik@math.bas.bg}
\thanks{The first named author was partially supported by the Bulgarian
  National Science Fund, Ministry of Education and Science of Bulgaria under
  contract KP-06-N82/6.}

\author{Ahmed Yekta \"Okten}
\address{A. Y. \"Okten\\
  Dipartimento di Matematica\\
  Universit\`a di Roma ``Tor Vergata''\\
  Via della Ricerca Scientifica 1\\
  00133 Roma, Italy}
\email{okten@mat.uniroma2.it}

\author{Pascal J. Thomas}
\address{P. J. Thomas\\Institut de Math\'ematiques de Toulouse\\
  UMR5219\newline Universit\'e de Toulouse\\CNRS, UPS\\
  F-31062 Toulouse Cedex 9, France}
\email{pascal.thomas@math.univ-toulouse.fr}

\date{}

\begin{document}

\begin{abstract}
We obtain a lower estimate for the Kobayashi--Royden metric near any
$C^{3,1}$-smooth boundary point of a bounded domain in $\C^n$.
We show that the matching upper estimate requires the Levi form at the
point either to have at least two negative eigenvalues or to be negative
semidefinite of rank one. This condition is also sufficient if the number
of positive eigenvalues of the Levi form is constant near the point,
even when the Levi rank varies.
Examples in $\C^2$ show that neither estimate extends in general to
$C^{3,\alpha}$ boundaries with $0<\alpha<1$.
\end{abstract}
\maketitle

\section{Introduction and main results}

Let $D$ be a domain in $\C^n$ and let $\D$ denote the unit disc in $\C$.
For $z\in D$ and $X\in\C^n$, the Kobayashi--Royden metric of $D$ is
defined by
\begin{equation}\label{krdef}
 \kappa_D(z;X):=\inf\left\{\frac1r:
 r>0,\ \exists\, f\in\mathcal O(r\D,D),\
 f(0)=z,\ f'(0)=X\right\}.
\end{equation}
We refer to \cite{JP} for background on invariant metrics.

Let $p\in\partial D$ be a $C^2$-smooth boundary point. Write
$\delta_D(z)=\dist(z,\partial D)$ and let $\rho$ be the signed distance
to $\partial D$, negative on $D$. For $z\in D$ sufficiently close to $p$,
there is a unique point $p_z\in\partial D$ closest to $z$. We use the
orthogonal decomposition
\[
 X=X_N+X_T,\qquad
 X_N\in\C\nu_{p_z},\quad X_T\in\cT_{p_z}\partial D,
\]
where $\nu_q$ is the outward unit normal at $q\in\partial D$ and
$\cT_q\partial D=\ker\partial\rho(q)$ is the complex tangent space. For $q$
near $p$, let $\cL_q$ denote the complex Hessian of the signed distance
$\rho$ at $q$, i.e. $\cL_q (X,Y) := \sum_{1\le j,k \le n}
\frac{\partial^2 \rho}{\partial z_j\partial \bar z_k} X_j \bar Y_k$. The
name ``Levi form'' and the notation $\cL_q$ will apply either to $\cL_q$
itself or, at a boundary point $q$, to the restriction
$\cL_q|_{\cT_q\partial D}$; in particular when mentioning the rank,
signature and kernel of $\cL_q$, as well as the condition $\cL_q\ne0$.
Context will make clear which is meant.

For nonnegative functions $f$ and $g$ we write $f\lesssim g$ if $f\le Cg$
for some constant $C>0$, and $f\sim g$ if $f\lesssim g$ and $g\lesssim f$.
All estimates near $p$ are uniform in $z\in D$ sufficiently close to $p$
and in $X\in\C^n$ unless otherwise specified.

Near a strongly pseudoconvex boundary point of a bounded domain, the
classical estimate
\[
 \kappa_D(z;X)\sim
 \frac{|X_N|}{\delta_D(z)}+\frac{|X_T|}{\sqrt{\delta_D(z)}}
\]
follows from \cite[Theorem~19.4.2]{JP} and the localization principle
\cite[Proposition~13.2.10]{JP}.

For a bounded pseudoconvex domain $D$ with smooth boundary of constant
Levi rank near $p$, Fu~\cite[Theorem~1.1]{Fu14} proved an estimate
which, in our notation, is equivalent to
\[
 \kappa_D(z;X)\sim
 \frac{|X_N|}{\delta_D(z)}
 +\frac{\sqrt{\cL_{p_z}(X_T)}}{\sqrt{\delta_D(z)}}+|X_T|.
\]

When $\cL_p$ has a negative eigenvalue, the normal and tangential
contributions may cancel. Writing $s_+=\max\{s,0\}$, we set
\begin{equation}\label{eq:general-target}
  A_D(z;X):=|X_T|
  +\frac{\sqrt{\bigl(|X_N|^2+8\delta_D(z)\cL_{p_z}(X_T)\bigr)_+}}
  {\delta_D(z)^{3/4}}.
\end{equation}

(Here one may equivalently use the Levi form of any local defining
function $r$ with $|\nabla r|=1$ on $\partial D$ near $p$.)
The coefficient $8=(2\sqrt2)^2$ in
\eqref{eq:general-target} comes from the threshold in
\cite[Lemma~7]{DNT}.

Krantz~\cite{Krantz} proved that
\[
 \kappa_D(z;\nu_{p_z})\gtrsim\delta_D(z)^{-3/4}
\]
near any $C^2$-smooth boundary point $p$ of a bounded domain $D$ and
observed that this rate is exact if $\cL_p$ has a negative eigenvalue.
See also \cite{FL,Fu94,Fu09}.

If $p$ is a $C^{2,1/2}$-smooth boundary point, then
$\partial\rho(z)=\partial\rho(p_z)$ and, for $z$ near $p$,
\[
 \bigl|\cL_z(X_T)-\cL_{p_z}(X_T)\bigr|
 \le C\delta_D(z)^{1/2}|X_T|^2.
\]
By $|\sqrt{s_+}-\sqrt{t_+}|\le\sqrt{|s-t|}$, replacing $\cL_{p_z}$ by
$\cL_z$ in \eqref{eq:general-target} changes the second term by at most
$C|X_T|$ and hence gives an equivalent quantity.

\begin{theorem}\label{T:lower}
Let $D$ be a bounded domain in $\C^n$, $n\ge2$. Near any $C^{3,1}$-smooth
boundary point $p$ of $D$ we have
\begin{equation}
 \kappa_D(z;X)\gtrsim A_D(z;X).
\end{equation}
\end{theorem}

\begin{theorem}\label{T:main}
Let $D$ be a bounded domain in $\C^n$, $n\ge2$, and let $p$ be a
$C^{3,1}$-smooth boundary point of $D$. Suppose that the Levi form
has a constant number (possibly zero) of positive
eigenvalues near $p$. Then
\begin{equation}\label{eq:mixed-two-sided}
 \kappa_D(z;X)\sim A_D(z;X)
\end{equation}
near $p$ if and only if $\cL_p$ either has at least two negative
eigenvalues or is negative semidefinite of rank one.
\end{theorem}

In Theorem~\ref{T:main}, the assumption that the number of positive eigenvalues
remains locally constant
is used only for sufficiency. Without it,
\eqref{eq:mixed-two-sided} may fail even at a real-analytic boundary
point with two negative Levi eigenvalues (Section~\ref{S:positive}).
If $\cL_p$ is indefinite with exactly one negative eigenvalue, even the
full Taylor series of a smooth boundary graph at $p$ need not determine
whether $\kappa_D(p-\delta\nu_p;X)$ stays bounded as $\delta\to0^+$
for a fixed complex tangential vector $X$ (Section~\ref{S:flat}).
Finally, the examples in Section~\ref{S:sharp} show that neither the
lower nor the upper estimate extends in general to $C^{3,\alpha}$-smooth
boundaries with $0<\alpha<1$.

\medskip
\noindent\textbf{Other invariant metrics.}
Let $D$ be bounded and let $p$ be a $C^2$-smooth boundary point at which
$\cL_p$ has a negative eigenvalue. Let $F_D$ denote the Sibony, Azukawa
or Kobayashi--Buseman pseudometric, or the largest holomorphically
contractible pseudometric bounded above by $\kappa_D$ whose
indicatrices are pseudoconvex. Then $C_D\le F_D\le\kappa_D$, where $C_D$ is the
Carath\'eodory pseudometric. As observed in \cite{DNT}, $C_D(z;X)\sim|X|$
near $p$, while \cite[Proposition~1]{DNT} gives
\begin{equation}\label{eq:other-invariant-metrics}
 F_D(z;X)\sim\frac{|X_N|}{\sqrt{\delta_D(z)}}+|X_T|.
\end{equation}

Consider also the second Kobayashi pseudometric
(cf.~\cite[\S\,4.3.4]{JP})
\[
 \kappa_D^{(2)}(z;X):=\inf_{X_1+X_2=X}
 \bigl(\kappa_D(z;X_1)+\kappa_D(z;X_2)\bigr).
\]
The estimate~\eqref{eq:other-invariant-metrics} also holds for
$\kappa_D^{(2)}$; see Proposition \ref{prop:promised}, in Section
\ref{kappatwo}.

\medskip
\noindent\textbf{Organization of the paper.}
Section~\ref{S:prelim} gives a change of coordinates fixing the normal
axis. In Section~\ref{S:lower} we prove Theorem~\ref{T:lower} by applying
a one-variable inequality on two perpendicular diameters of an analytic
disc. In Section~\ref{S:mixed-upper} we use the stability of the number
of positive Levi eigenvalues to control the tangential cubic terms and
construct the discs giving the upper estimate.
Section~\ref{S:counterexample} proves the necessity of the signature
condition in Theorem~\ref{T:main}. Section~\ref{S:examples} contains
the examples discussed above. Section~\ref{kappatwo} treats the
pseudometric $\kappa_D^{(2)}$.

\section{Preliminaries}\label{S:prelim}

Throughout the proofs we write
\[
 q=p_z,\qquad \delta=\delta_D(z),\qquad z=q-\delta\nu_q,
\]
and use the identity $\nabla\rho(z)=\nu_q$. In particular, if
$\partial\rho(z)X=\sum_{j=1}^n\rho_{z_j}(z)X_j$, then
\begin{equation}\label{eq:normal-gradient}
 2\partial\rho(z)\nu_q=1,\qquad 2|\partial\rho(z)X|=|X_N|.
\end{equation}
Recall also that the signed distance has the same regularity as the boundary
in the cases considered here. Indeed, the local inverse of the normal
coordinate map $(q,s)\mapsto q+s\nu_q$ gives the closest point and the signed
distance. For a $C^{3,1}$-smooth boundary this inverse is
$C^{2,1}$-smooth. Since the gradient of the signed distance is the
unit normal at the closest point, $\rho$ is $C^{3,1}$-smooth.
The same argument applies to a $C^2$-smooth boundary.

We first put the boundary in a form which will be useful in
Sections~\ref{S:mixed-upper} and~\ref{S:counterexample}. At this stage
the Levi form may be degenerate.

\begin{lemma}\label{L:Taylor-normal}
Let $p$ be a $C^{3,1}$-smooth boundary point of $D$.
For $z\in D$ sufficiently close to $p$, there are local biholomorphic
coordinates $(\zeta,w)\in\C\times\C^{n-1}$ in which $q=0$, $z=(-\delta,0)$
and the domain is given locally by
\begin{equation}\label{eq:Taylor-model}
 x<-\cL_q(w)+\Theta_q(w,\bar w)+R_q(y,w),\qquad \zeta=x+iy,
\end{equation}
where $\Theta_q$ is a real-valued homogeneous polynomial of degree three and
\begin{equation}\label{eq:Taylor-rem}
 |R_q(y,w)|\le C(y^2+|w|^4).
\end{equation}
After the initial translation and unitary change of coordinates, the
normal axis is fixed pointwise. If $(a,W)$ is the image of $X$ under the
differential at $z$, then, identifying the complex tangent space with
$\C^{n-1}$ by the unitary map, we have
\begin{equation}\label{eq:Taylor-transfer}
 W=X_T,\qquad \bigl||a|-|X_N|\bigr|\le C\delta|X_T|.
\end{equation}
The coefficients of $\Theta_q$ and the constants in these estimates are
uniformly bounded for $q$ near $p$.
\end{lemma}

\begin{proof}
By a translation and a unitary map we may assume that $q=0$ and that
$\nu_q$ is the positive real unit vector on the $\zeta$-axis.
Thus $z=(-\delta,0)$. Since $\rho_x(0)=1$ and the other first derivatives
vanish at $0$, we may solve the equation $\rho=0$ for $x$. On the boundary
we have $x=O((|y|+|w|)^2)$. Consequently, the terms of degree two in the
Taylor expansion of $\rho$ which contain $x$ contribute only terms of
order at least three to the equation of the graph. We obtain
\[
 x=-\cL_q(w)+\Ree P_2(w)+y\Ree\ell(w)+hy^2+
 O\bigl((|y|+|w|)^3\bigr),
\]
where $P_2$ is a holomorphic homogeneous quadratic polynomial, $\ell$ is
complex linear and $h$ is real. Here the term $-\cL_q(w)$ comes from the
terms of bidegree $(1,1)$ in the tangential variables.

To remove the second and third terms on the right, put
\[
 \zeta'=\zeta-P_2(w)+i\zeta\ell(w),\qquad w'=w.
\]
Indeed,
\[
 \Ree(i\zeta\ell(w))=-y\Ree\ell(w)-x\Ime\ell(w),
\]
and $x\Ime\ell(w)$ is of order at least three on the boundary.
Since $y'=y+O((|y|+|w|)^2)$, the quadratic part of the new graph is
$-\cL_q(w)+h(y')^2$. Dropping the primes, let $\Theta_q$ be the purely
tangential part of its cubic Taylor polynomial. All remaining cubic
terms contain $y$ and are $O(y^2+|w|^4)$, since
$2|y||w|^2\le y^2+|w|^4$. The $C^{3,1}$ regularity bounds the Taylor
remainder by $C(|y|+|w|)^4$. This proves \eqref{eq:Taylor-model}
and \eqref{eq:Taylor-rem}.

All coefficients used above are bounded independently of $q$ near $p$.
The change fixes $(\zeta,0)$ for every $\zeta$ and its inverse is given by
$\zeta=(\zeta'+P_2(w))/(1+i\ell(w))$. Thus the maps and their inverses
are defined and uniformly bounded on fixed neighborhoods in the respective
coordinates. Finally, if $X=(\xi,X_T)$ in the unitary coordinates, then
$|\xi|=|X_N|$ and
\[
 a=\xi-i\delta\ell(X_T),\qquad W=X_T.
\]
This proves \eqref{eq:Taylor-transfer}.
\end{proof}

For a $C^2$-smooth boundary the same quadratic change of coordinates
still gives \eqref{eq:Taylor-transfer}. By the second-order Taylor
expansion, the boundary graph then has the form
\begin{equation}\label{eq:C2model}
 x=-\cL_q(w)+O(y^2)+o(|w|^2),
\end{equation}
uniformly for $q$ near $p$.

We shall also make a linear change of the tangential variables, under
which $-\cL_q$ becomes a Hermitian form $\Q$ on $\C^{n-1}$.
For $d>0$ put
\begin{equation}\label{eq:model-target}
 B_d(a,W):=|W|+\frac{\sqrt{\bigl(|a|^2-8d\,\Q(W)\bigr)_+}}{d^{3/4}}.
\end{equation}

\begin{lemma}\label{L:Taylor-stability}
Suppose that $(a,W)\in\C\times\C^{n-1}$ satisfies
\begin{equation}\label{eq:transfer}
 |W|\sim|X_T|,\qquad \Q(W)=-\cL_q(X_T),\qquad
 \bigl||a|-|X_N|\bigr|\le C\delta|X_T|,
\end{equation}
with constants independent of $z$ and $X$. Then
\begin{equation}\label{eq:Taylor-stability}
 B_\delta(a,W)\sim A_D(z;X).
\end{equation}
\end{lemma}

\begin{proof}
Put $R(t)=\sqrt{(t^2-8\delta\Q(W))_+}$ for $t\ge0$. By \eqref{eq:transfer},
the numerators in \eqref{eq:general-target} and \eqref{eq:model-target}
for $d=\delta$ are $R(|X_N|)$ and $R(|a|)$, respectively.

The two terms under the square root may cancel. To estimate the
difference without dividing by either numerator, put
\[
 s=\min\{|X_N|,|a|\},\qquad h=\bigl||a|-|X_N|\bigr|.
\]
Since
$|\Q(W)|=|\cL_q(X_T)|\le C|X_T|^2$, we have
\[
 s^2\le R(s)^2+C\delta|X_T|^2,\qquad
  s\le R(s)+C\sqrt\delta\,|X_T|.
\]
Using $(u+v)_+\le u_++v$ for $v\ge0$ and $h\le C\delta|X_T|$, we obtain
\begin{align*}
 R(s+h)^2&\le R(s)^2+2sh+h^2\\
 &\le (R(s)+h)^2+C\sqrt\delta\,h|X_T|\\
 &\le (R(s)+h)^2+C\delta^{3/2}|X_T|^2.
\end{align*}
Since $R$ is nondecreasing, taking square roots gives
\[
 \bigl|R(|a|)-R(|X_N|)\bigr|=R(s+h)-R(s)
 \le h+C\delta^{3/4}|X_T|\le C'\delta^{3/4}|X_T|.
\]
Thus the second terms in $B_\delta(a,W)$ and $A_D(z;X)$ differ by at
most $C'|X_T|$. Since $|W|\sim|X_T|$, this proves \eqref{eq:Taylor-stability}.
\end{proof}

\section{\texorpdfstring{Proof of Theorem~\ref{T:lower}}{Proof of Theorem 1}}
\label{S:lower}

If $f$ is an analytic disc centered at $z$ with values in $D$, the
function $u=-\rho\circ f$ is positive. Its first derivatives at $0$
determine the length of the normal component of $f'(0)$, while its
Laplacian at $0$ is $-4\cL_z(f'(0))$. We first give an inequality
relating these quantities.

\begin{lemma}
Let $u\ge0$ be a $C^{3,1}$-smooth function on a disc centered at $0$ in
$\R^2$. Then
\begin{equation}\label{eq:gradient}
 |\nabla u(0)|^2\le 2u(0)\Delta u(0)+C \|u\|_{3,1}^{1/2} u(0)^{3/2},
\end{equation}
where $C$ depends only on the radius of the disc and $\|u\|_{3,1}$ denotes
the $C^{3,1}$ norm of $u$.
\end{lemma}

\begin{proof}
If $u(0)=0$, $0$ is a minimum and the inequality reduces to $0=0$, so we may
assume $u(0)>0$. By homogeneity, we may assume that $\|u\|_{3,1}=1$.

Put $v(s)=u(s,0)$ and let $P_3(v)$ be the Taylor polynomial of $v$ of degree
three at $0$. We first choose $K>0$, independent of $v$ under the
assumptions of the lemma, such that
\begin{equation}\label{eq:positive-quartic}
 P(s):=P_3(v)(s)+Ks^4 > 0,\qquad s\in\R.
\end{equation}
Indeed, if $r_0$ is half the radius of the disc, then
$|v(s)-P_3(v)(s)|\le  C\|u\|_{3,1}|s|^4$ for $|s|\le r_0$.
As $v\ge0$, and $v(s)>0$ on a neighborhood of $0$,
 choosing $K$ large enough gives \eqref{eq:positive-quartic} on $[-r_0,r_0]$.
For $|s|\ge r_0$ the coefficients of $P_3(v)$ are uniformly bounded and
$1+|s|+|s|^2+|s|^3\le C(r_0)|s|^4$. Thus increasing $K$ if necessary
gives \eqref{eq:positive-quartic} on the whole real line.

The zeros of $P$ are nonreal and occur in conjugate pairs. Taking one zero
from each conjugate pair, counted with multiplicity, we obtain $a,b\in\C$
such that
\[
 P(s)=|a+bs+\sqrt K s^2|^2,\qquad s\in\R.
\]
Comparing the coefficients of $1$, $s$, and $s^2$, we get
\[
 |a|^2=v(0),\qquad v'(0)=2\Ree(\bar a b),\qquad
 \tfrac12 v''(0)=|b|^2+2\Ree(\bar a \sqrt K).
\]
It follows that
\begin{align*}
 v'(0)^2&\le4v(0)|b|^2
 =2v(0)v''(0)-8v(0)\Ree(\bar a \sqrt K)\\
 &\le2v(0)v''(0)+8\sqrt K\,v(0)^{3/2}.
\end{align*}
Thus $u_x(0)^2\le2u(0)u_{xx}(0)+8\sqrt K\,u(0)^{3/2}$.
Applying the same argument to $u(0,s)$ gives the corresponding inequality
for $u_y(0)^2$. Adding the two inequalities proves \eqref{eq:gradient}.
\end{proof}

\begin{proof}[Proof of Theorem~\ref{T:lower}]
Let $r>0$ and let $\varphi\in\mathcal O(r\D,D)$ be such that
$\varphi(0)=z$ and $\varphi'(0)=X$. By \eqref{krdef} it suffices to show
that $rA_D(z;X)\le C$, where $C$ is independent of $z$, $X$, $r$ and the
disc. Put $f(t)=\varphi(rt)$. Then $f\in\mathcal O(\D,D)$, $f(0)=z$
and $f'(0)=rX$.

Since $D$ is bounded, Cauchy's estimates give $r|X|\le C$ and uniform
bounds for the first four derivatives of $f$ on $\frac12\D$. In particular,
$|f(t)-z|\le C|t|$ there. Thus, for $z$ sufficiently close to $p$, there
exists $r_0>0$ independent of $z$ and $f$ such that $f(r_0\D)$ is contained
in a fixed neighborhood of $p$ where $\rho$ is $C^{3,1}$-smooth.
It follows that $u=-\rho\circ f$ is positive on $r_0\D$ and has uniformly
bounded $C^{3,1}$ norm there.

We have $u(0)=\delta$ and $u_t(0)=-r\partial\rho(z)X$. Hence, by
\eqref{eq:normal-gradient},
\[
 |\nabla u(0)|=2|u_t(0)|=r|X_N|.
\]

Since $f$ is holomorphic,
$ \Delta u(0)=4u_{t\bar t}(0)  =-4\cL_z(f'(0))  =-4r^2\cL_z(X)$.

In particular, this expression is independent of $f''(0)$.
Substitution in \eqref{eq:gradient} gives
\begin{equation}\label{eq:H}
 r^2\bigl(|X_N|^2+8\delta\cL_z(X)\bigr)
 \le C\delta^{3/2}.
\end{equation}

It remains to replace $\cL_z(X)$ by $\cL_q(X_T)$.
First, since $\cL_z$ is uniformly bounded and $r|X|\le C$, we have
\[
 r^2|X_N|^2\le C\delta(r|X|)^2+C\delta^{3/2}\le C\delta.
\]
Next, since $|z-q|=\delta$ and the second derivatives of $\rho$ are
Lipschitz, we have
\begin{align*}
 |\cL_z(X)-\cL_q(X)|&\le C\delta|X|^2,\\
 |\cL_q(X)-\cL_q(X_T)|&\le C|X-X_T|(|X|+ |X_T|)  \le C|X_N||X|.
\end{align*}
Multiplying by $\delta r^2$ and using $r|X_N|\le C\sqrt\delta$, we obtain
\[
 \delta r^2|\cL_z(X)-\cL_q(X_T)|
 \le C\bigl(\delta^2(r|X|)^2+\delta(r|X_N|)(r|X|)\bigr)
 \le C\delta^{3/2}.
\]
It follows from \eqref{eq:H} that
\[
 r^2\bigl(|X_N|^2+8\delta\cL_q(X_T)\bigr)_+\le C\delta^{3/2}.
\]
Together with $r|X_T|\le C$ this gives $rA_D(z;X)\le C$, as desired.
\end{proof}

\section{Normalization and the upper estimate}\label{S:mixed-upper}

\subsection{Normalization}
Let $p$ be a $C^{3,1}$-smooth boundary point of $D$. Denote by $m_-$,
$m_+$ and $m_0$ the numbers of negative, positive and zero eigenvalues
of $\cL_p$, respectively, counted with multiplicity.

Write $w=(w_-,w_+,w_0)\in\C^{m_-}\times\C^{m_+}\times\C^{m_0}$.
We shall use Hermitian forms of the type
\begin{equation}\label{eq:signature-Q}
 \Q(w)=|w_-|^2-|w_+|^2+\Q_0(w_0), \quad |\Q_0(w_0)|\le |w_0|^2,
\end{equation}
where $\Q_0$ may depend on $q$. Let $J_0$ represent $\Q_0$ and put
\begin{equation}
\label{eq:J}
 Jw=(w_-,-w_+,J_0w_0),\qquad \Q(u,w)=\langle u,Jw\rangle,
\end{equation}
where the Hermitian product is linear in the first variable.
Thus $J$ is self-adjoint and $\|J\|\le1$.

\begin{lemma}\label{L:normal}
Assume the same hypotheses as in Lemma \ref{L:Taylor-normal}.

For $z\in D$ sufficiently close to $p$, there is a local biholomorphic
change of coordinates $\Phi_q$ such that $\Phi_q(q)=0$,
$\Phi_q(z)=(-\delta,0)$ and the image of $D$ is given locally by
\begin{equation}\label{eq:model}
 \Ree\zeta<\Q(w)+2\Ree P(w)+E(\Ime\zeta,w),\qquad
 |E(y,w)|\le C_0(y^2+|w|^4).
\end{equation}
Here $\Q$ is as in \eqref{eq:signature-Q} and $P(w)=P(w,\bar w)$ is a
polynomial of bidegree $(2,1)$ with coefficients bounded by $C_0$.

The changes of coordinates and their inverses are defined and uniformly
bounded on balls of fixed radius about $q$ and $0$, respectively, and
$C_0$ is independent of $q$. If $(a,W)=d\Phi_q(z)X$, then
\begin{equation}\label{eq:comparison}
 A_D(z;X)\sim B_\delta(a,W),
\end{equation}
where $B_\delta$ is given by \eqref{eq:model-target}.
\end{lemma}

\begin{proof}
Apply Lemma~\ref{L:Taylor-normal}. By continuity, $m_-$ negative and
$m_+$ positive eigenvalues of $\cL_q$ stay uniformly away from zero.
The remaining $m_0$ eigenvalues tend to zero as $q\to p$.
In an orthonormal eigenbasis of $\cL_q$,
multiply the coordinates corresponding to the first two groups by
the square roots of the absolute values of their eigenvalues, leaving
the last $m_0$ coordinates unchanged. The resulting linear map $L_q$
and its inverse are uniformly bounded. We have
$\Q(L_qX_T)=-\cL_q(X_T)$ with $\Q$ as in \eqref{eq:signature-Q},
where the eigenvalues of $\Q_0$ are the negatives of the last $m_0$
eigenvalues of $\cL_q$.

In the new variables write the tangential cubic $\Theta_q$ (from Lemma
\ref{L:Taylor-normal}) as $2\Ree(H(w)+P(w))$, where $H(w)=H(w,\bar w)$ and
$P(w)=P(w,\bar w)$ have bidegrees $(3,0)$ and $(2,1)$, respectively. The
change $\zeta'=\zeta-2H(w)$ gives \eqref{eq:model}, since
$|\Ime\zeta'-\Ime\zeta|=O(|w|^3)$. All coefficients are uniformly bounded.
The changes and their inverses are defined on uniform neighborhoods by
Lemma~\ref{L:Taylor-normal} and the bounds on $L_q$ and $L_q^{-1}$. The last
change fixes the normal axis and its differential there is the identity.
Thus \eqref{eq:Taylor-transfer} gives
\[
 W=L_qX_T,\qquad \Q(W)=-\cL_q(X_T),\qquad
 \bigl||a|-|X_N|\bigr|\le C\delta|X_T|.
\]
Since $|W|\sim|X_T|$, Lemma~\ref{L:Taylor-stability} gives
\eqref{eq:comparison}.
\end{proof}

\begin{lemma}\label{L:normal_cst}
Use the same hypotheses and notations as in Lemma \ref{L:normal}, but assume
furthermore in \eqref{eq:J} that $ 0\le\Q_0(w_0)\le |w_0|^2$ for $q$ in a neighborhood of $p$, so the number
of positive eigenvalues of $\cL_q$ remains constant in that neighborhood  
(the number of negative eigenvalues may increase). Then
\begin{equation}\label{eq:cubic}
 |P(w)|\le C_0|w|^2\max\bigl\{|Jw|,\sqrt{\Q(w)_+}\bigr\}.
\end{equation}
\end{lemma}

\begin{proof}
Let $r$ be the defining function
obtained by subtracting the right side of \eqref{eq:model} from
$\Ree\zeta$. The graph construction and the uniform bounds on the
coordinate changes give a uniform $C^{3,1}$ bound for $r$ on a fixed
neighborhood of the origin.

Fix a unit vector $v\in\C^{n-1}$. For $s\in\C$ near $0$, let $m_s$ be
the boundary point with $\Ime\zeta=0$ and $w=sv$. Identify $\C^{n-1}$
with the complex tangent space at $m_s$ by the map
\[
 Y_s(u)=\left(-\frac{\partial_w r(m_s)u}{\partial_\zeta r(m_s)},u\right).
\]
Let $H_s$ be the self-adjoint operator determined by
$\langle H_su,u\rangle=\cL^r_{m_s}(Y_s(u))$, where $\cL^r$ denotes
the Levi form of $r$. Since $\partial_\zeta r(0)=1/2$, the entries of $H_s$ have
uniformly bounded $C^{1,1}$ norms on a fixed disc, independently of
$q$ and $v$. In particular, $H_0=-J$ and $\|H_s-H_0\|\le C|s|$.

The number of positive Levi eigenvalues is preserved by biholomorphic
changes of coordinates and by changes of defining function with the
same sign. Thus $H_s$ has exactly $m_+$ positive eigenvalues. At $s=0$
they all equal $1$, so on a smaller fixed disc they are all at least
$1/2$. Since $\lambda\le2\lambda^2$ for $\lambda\le0$ or $\lambda\ge1/2$,
we obtain, also when $m_+=0$,
\begin{equation}\label{eq:levi-bound}
 \langle H_sv,v\rangle\le2|H_sv|^2
 \le4|Jv|^2+C|s|^2.
\end{equation}

On the other hand,
\begin{equation}\label{eq:phi}
 -\langle H_sv,v\rangle=\Q(v)+4\Ree\bigl(sP(v)\bigr)+O(|s|^2).
\end{equation}
Indeed, the first component of $Y_s(v)$ is $O(|s|)$ and the mixed
normal--tangential entries of the complex Hessian of $r$ vanish at $0$ by
\eqref{eq:model}. Hence the terms involving that component are $O(|s|^2)$.
The tangential entries are independent of $\Ree\zeta$, so the remaining
contribution to $\langle H_sv,v\rangle$ is
$\partial_s\partial_{\bar s}r(0,sv)$. Then
$\partial_s\partial_{\bar s}\bigl(2\Ree(s^2\bar sP(v))\bigr) = 4\Ree(sP(v))$,
and the second derivatives of $E(0,sv)$ are $O(|s|^2)$ since its Taylor
polynomial through degree three vanishes and it is uniformly $C^{3,1}$.

Combining \eqref{eq:levi-bound} and \eqref{eq:phi}, we get
\[
 0\le 4|Jv|^2+\Q(v)+4\Ree\bigl(sP(v)\bigr)+C|s|^2.
\]
Since $|P(v)|$ is uniformly bounded, we may increase $C$ and take
$s=-2\overline{P(v)}/C$. This gives
\[
 |P(v)|^2\le\tfrac C4\bigl(4|Jv|^2+\Q(v)_+\bigr).
\]
By homogeneity this proves \eqref{eq:cubic} after increasing $C_0$.
\end{proof}

\subsection{Construction of the discs}

Fix a ball $U$ about $0$ in $\C^n$. For small $d>0$, let $\mathcal G$
be the component containing $(-d,0)$ of the open set
\[
 \{(\zeta,w)\in U:\Ree\zeta<\Q(w)+2\Ree P(w)+E(\Ime\zeta,w)\},
\]
where $\Q$, $P$ and $E$ satisfy the assumptions of Lemma~\ref{L:normal_cst}.
The estimates below are uniform in $\Q$, $P$ and $E$ for fixed $U$ and $C_0$.

For the quadratic term of the disc we use only the first factor
$E_-=\C^{m_-}\times\{0\}\times\{0\}$ in \eqref{eq:signature-Q}.

\begin{lemma}\label{L:negative-correction}
Suppose that either $m_-=1$ and $m_+=0$, or $m_-\ge2$. Then, for every
$W\in\C^{n-1}$, there is a unit vector $\eta\in E_-$ such that
\[
 \Q(\eta)=1,\qquad 0\le\Q(\eta,W)\le\sqrt{\Q(W)_+}.
\]
\end{lemma}

\begin{proof}
If $m_-=1$ and $m_+=0$, then $\Q(W)\ge|W_-|^2$. Choose the phase of a
unit vector $\eta\in E_-$ so that $\Q(\eta,W)=|W_-|$.

If $m_-\ge2$, choose $\eta=(\eta_-,0,0)$ with $|\eta_-|=1$ and
$\eta_-\perp W_-$. Then $\Q(\eta,W)=0$.
\end{proof}

\begin{proposition}\label{P:upper-model}
Suppose that either $m_-=1$ and $m_+=0$, or $m_-\ge2$. Then there are
constants $d_0>0$ and $C>0$, depending only on $U$ and $C_0$, such that
for $0<d<d_0$ and $(a,W)\in\C\times\C^{n-1}$,
\begin{equation}\label{eq:mixed-upper-model}
 \kappa_{\mathcal G}\bigl((-d,0);(a,W)\bigr)\le C B_d(a,W).
\end{equation}
\end{proposition}

\begin{proof}
If $(a,W)=0$, there is nothing to prove. By homogeneity we may multiply
the vector by a complex constant so that $a\ge0$ and
\begin{equation}\label{eq:normalized-vector}
 B_d(a,W)=|W|+\frac{\sqrt{\bigl(a^2-8d\,\Q(W)\bigr)_+}}{d^{3/4}}=1.
\end{equation}
By \eqref{krdef}, it suffices to construct a disc $\varphi=(f,g):\D\to U$
with $\varphi(0)=(-d,0)$ and $\varphi'(0)=\varepsilon(a,W)$ such that
\begin{equation}\label{eq:disc-criterion}
 S(t):=\Q(g(t))+2\Ree P(g(t))-\Ree f(t)>|E(\Ime f(t),g(t))|
\end{equation}
for $t\in\D$, where $\varepsilon>0$ is independent of $d$, $a$ and $W$.
Indeed, \eqref{eq:disc-criterion} ensures that $\varphi(\D)\subset\mathcal G$.

By \eqref{eq:normalized-vector}, $|W|\le1$ and
$a^2\le8d\,\Q(W)+d^{3/2}$.
Put
\begin{equation}\label{eq:b}
 b:=\Q(W)+\frac{\sqrt d}{8},\qquad
 0\le a^2\le8db.
\end{equation}
In particular $b\ge0$, $b\le1+\sqrt d/8$ and $a\le C\sqrt d$.
Choose $\eta$ as in Lemma~\ref{L:negative-correction}. Since
$\Q(W)_+\le b$, we have
\begin{equation}\label{eq:eta}
 \Q(\eta)=1,\qquad 0\le\Q(\eta,W)\le\sqrt b.
\end{equation}

We claim that there are a vector $B$ and a number $\sigma\in\C$ such that
\begin{equation}\label{eq:B-sigma}
 \Q(B,W)=\sigma-P(W),\qquad |B|\le C_0|W|^2,\qquad
 |\sigma|\le C_0|W|^2\sqrt{\Q(W)_+}.
\end{equation}
If $JW\ne0$ and $|JW|\ge\sqrt{\Q(W)_+}$, take
\[
 B=-\frac{P(W)}{|JW|^2}JW,\qquad \sigma=0.
\]
Then $\Q(B,W)=\langle B,JW\rangle=-P(W)$ by \eqref{eq:J}, and
\eqref{eq:cubic} gives the bound on $B$. Otherwise, take $B=0$ and
$\sigma=P(W)$. In this case $|JW|\le\sqrt{\Q(W)_+}$, so
\eqref{eq:cubic} gives the bound on $\sigma$, including when $JW=0$.

For each fixed $W$ the vector $B$ is constant along the disc. Put
\[
 g(t)=\varepsilon(tW+t^2\eta)+\varepsilon^2t^2B,\qquad
t=x+iy,\quad 0<\varepsilon<1.
\]
Since $P$ has bidegree $(2,1)$ and $|W|\le1$,
\[
 P(g(t))=\varepsilon^3 t|t|^2P(W)+O(\varepsilon^3|t|^4).
\]
By \eqref{eq:B-sigma}, since $\Q(\eta,W)$ is real and $\Q(\eta)=1$, we get
\begin{multline}\label{eq:Qg}
 \Q(g(t))+2\Ree P(g(t))
 \\
 =\varepsilon^2\Q(W)|t|^2
 +2\varepsilon^2\Q(\eta,W) |t|^2 \Ree t
 +2\varepsilon^3\Ree (t|t|^2 (\Q(B,W) +P(W) ))
  +\varepsilon^2|t|^4+O(\varepsilon^3|t|^4)
\\
=\varepsilon^2\Q(W)|t|^2
 +2\varepsilon^2\Q(\eta,W) |t|^2 \Ree t
 +2\varepsilon^3\Ree(\sigma t)|t|^2
 +\varepsilon^2|t|^4+O(\varepsilon^3|t|^4).
\end{multline}

For the normal component we start with
\[
f_0(t)=-d+\varepsilon at-\varepsilon^2 b t^2.
\]

Since $\varepsilon^2\Q(W)|t|^2 = \varepsilon^2 (b-\frac{\sqrt d}8 )|t|^2$ and
$|t|^2+\Ree t^2=2(\Ree t)^2$, we have
\begin{equation}
\label{eq:QWf}
 \varepsilon^2\Q(W)|t|^2-\Ree f_0(t)
 =d-\varepsilon a\Ree t+2 \varepsilon^2 b (\Ree t)^2
 -\tfrac18\varepsilon^2\sqrt d\,|t|^2
 =: T-\tfrac18\varepsilon^2\sqrt d\,|t|^2.
\end{equation}
Since $0\le a\le 2\sqrt{2b d}$ by \eqref{eq:b},
we have
\begin{multline}\label{eq:T}
T=d-\varepsilon a\Ree t+2 \varepsilon^2 b (\Ree t)^2
\\
= \left(\sqrt d-\varepsilon{\sqrt{2b}} \Ree t \right)^2
 + \varepsilon(2\sqrt{2b d}-a)\Ree t
 \ge
 \begin{cases}
  (\sqrt d-\varepsilon{\sqrt{2b}} \Ree t)^2,& \Ree t\ge0,\\
  d+2\varepsilon^2 b (\Ree t)^2,& \Ree t<0.
 \end{cases}
\end{multline}
In particular,
\begin{equation}
\label{eq:lessthanT}
|\sqrt d-\varepsilon{\sqrt{2b}} \Ree t|\le\sqrt{2T} \mbox{ for all }t.
\end{equation}

By \eqref{eq:Qg} and \eqref{eq:QWf}, we have
\begin{multline} \label{eq:QPf}
 \Q(g(t))+2\Ree P(g(t))-\Ree f_0(t)
 \\
 = T
 +2\varepsilon^2\Q(\eta,W) |t|^2 \Ree t
 +\varepsilon^2 (2\varepsilon \Ree(\sigma t) -\tfrac18 \sqrt d) |t|^2
 +\varepsilon^2|t|^4+O(\varepsilon^3|t|^4).
\end{multline}

We seek a holomorphic correction to $f_0$ whose real part agrees with this
expression up to an error of order at most
$\varepsilon \sqrt T\,|t|^2 \le \frac12 (T + \varepsilon^2|t|^4)$.

Recall that we seek to bound the left hand side of \eqref{eq:QPf} from
below. For $\Ree t\ge0$,
\newline
$2\varepsilon^2\Q(\eta,W) |t|^2 \Ree t\ge 0$
and can be omitted. For $\Ree t<0$,
\eqref{eq:eta} and \eqref{eq:T} give
\begin{equation}
\label{eq:epsQW}
 2\varepsilon^2\Q(\eta,W)|\Ree t||t|^2 \le 2\varepsilon^2 \sqrt b|\Ree t||t|^2
 \le\sqrt{2T}\,\varepsilon|t|^2,
\end{equation}
so again the term can be absorbed by the others. Therefore we need to take
care of
$\varepsilon^2 (2\varepsilon \Ree(\sigma t) -\tfrac18 \sqrt d) |t|^2$. We
will use \eqref{eq:lessthanT} to consider that
$|\sqrt d-\varepsilon{\sqrt{2b}} \Ree t|$ is a small error.

Since $|\sigma|\le C_0\sqrt b$ by \eqref{eq:B-sigma}, we can write
\[
 2\sigma={\sqrt{2b}}(c+\tfrac18),\qquad |c|\le\sqrt2\,C_0+\tfrac18
\]
with $c=-\tfrac18$ if $b=0$.  Then
\[
\varepsilon^2 (2\varepsilon \Ree(\sigma t) -\tfrac18 \sqrt d) |t|^2 =
\varepsilon^2 \varepsilon {\sqrt{2b}}  \Ree(c t|t|^2 )
-\frac{\varepsilon^2}8(\sqrt d-\varepsilon{\sqrt{2b}} \Ree t)|t|^2.
\]
The second term is $O(\varepsilon (T + \varepsilon^2|t|^4))$ and can be
absorbed.

Now we use $t|t|^2 = t^2 \bar t = t^2 (t+\bar t) - t^3=t^2 2 \Ree t - t^3$,
so that
\begin{multline}
\label{eq:epserr}
\varepsilon^2 \varepsilon {\sqrt{2b}}  \Ree(c t|t|^2)
= 2 \varepsilon^2 \varepsilon {\sqrt{2b}} \Ree(c t^2) \Ree t
-  \varepsilon^2 \varepsilon {\sqrt{2b}}  \Ree(c t^3)
\\
= - 2 \Ree(c t^2) (\sqrt d - \varepsilon {\sqrt{2b}} \Ree t) \varepsilon^2
+ \Ree \left( c(2\sqrt d -\varepsilon {\sqrt{2b}} t)t^2 \right) \varepsilon^2.
\end{multline}
The first term is again an error term, the second term is the real part of a
holomorphic polynomial. We therefore set
\begin{equation}\label{eq:f}
 f(t)=f_0(t)+\varepsilon^2 c(2\sqrt d-\varepsilon{\sqrt{2b}} t)t^2.
\end{equation}
The term we have added is holomorphic and vanishes to second order at $0$,
so does not change the values and derivatives of $\varphi$ at $t=0$.

From \eqref{eq:QPf}, \eqref{eq:epsQW} and \eqref{eq:epserr}, we deduce
\begin{multline}
\label{eq:margin}
S(t) = \Q(g(t))+2\Ree P(g(t))-\Ree f(t)
\\
\ge T   +\varepsilon^2|t|^4 - \sqrt{2T}\,\varepsilon|t|^2
+ O (\varepsilon (T   +\varepsilon^2|t|^4))
+ O(\varepsilon^3|t|^4) \ge \frac14 (T   +\varepsilon^2|t|^4),
\end{multline}
for $\varepsilon$ well chosen and all $t$ with $|t|<1$.

\medskip
\noindent\textbf{Claim.} If $\varepsilon$ and $d_0$ are sufficiently small,
then $\varphi(\D)\subset U$ and \eqref{eq:disc-criterion} holds for
$0<d<d_0$.

By \eqref{eq:b}, \eqref{eq:B-sigma} and \eqref{eq:f},
\[
 |f(t)+d|\le C\varepsilon\sqrt d\,|t|+C\varepsilon^2|t|^2,\qquad
 |g(t)|\le C\varepsilon|t|.
\]
This gives the inclusion for small $\varepsilon$ and $d_0$. Moreover,
$\sqrt d\le\sqrt{2T}+\varepsilon{\sqrt{2b}}|x|$ by \eqref{eq:T}, so
\[
 |\Ime f(t)|\le C\varepsilon\sqrt T\,|t|+C\varepsilon^2|t|^2.
\]
It follows from \eqref{eq:model} that
\[
 |E(\Ime f(t),g(t))|\le C_0\bigl((\Ime f(t))^2+|g(t)|^4\bigr)
 \le C\varepsilon^2\bigl(T+\varepsilon^2|t|^4\bigr).
\]
Since $T\ge0$ and $T(0)=d>0$, the last factor is strictly positive.
Taking $C\varepsilon^2<1/4$ and using \eqref{eq:margin} proves
\eqref{eq:disc-criterion}.

\medskip
The same $\varepsilon$ and $d_0$ work for every vector satisfying
\eqref{eq:normalized-vector}. Thus
$\kappa_{\mathcal G}((-d,0);(a,W))\le1/\varepsilon$ under this
normalization. By homogeneity this proves
\eqref{eq:mixed-upper-model}.
\end{proof}

We now return to the original domain.

\begin{proposition}\label{P:upper}
Let $D$ be a domain in $\C^n$, $n\ge2$, and let $p$ be a $C^{3,1}$-smooth
boundary point of $D$. Suppose that the number of positive eigenvalues
of the Levi form is constant near $p$ and that $\cL_p$ either has at
least two negative eigenvalues or is negative semidefinite of rank one.
Then, near $p$,
\[
 \kappa_D(z;X)\lesssim A_D(z;X).
\]
\end{proposition}

\begin{proof}
Let $\Phi_q$ be the change of coordinates given by Lemma~\ref{L:normal}
and put $(a,W)=d\Phi_q(z)X$. Choose a fixed ball $U$ about $0$ on which
the inverse is defined and \eqref{eq:model} holds for all $q$ near $p$.
The component of the local image of $D$ in $U$ which contains
$(-\delta,0)$ is a domain $\mathcal G$ as above with $d=\delta$.
Since the number of positive eigenvalues is constant near $p$,
Lemma~\ref{L:normal_cst} applies for $q$ near $p$.
By hypothesis, either $m_-\ge2$ or $m_-=1$ and $m_+=0$, so
Proposition~\ref{P:upper-model} applies.

Since $\Phi_q^{-1}$ maps $\mathcal G$ holomorphically into $D$, the
decreasing property of the Kobayashi--Royden metric,
Proposition~\ref{P:upper-model} and \eqref{eq:comparison} give
\[
 \kappa_D(z;X)\le
 \kappa_{\mathcal G}\bigl((-\delta,0);(a,W)\bigr)
 \lesssim B_\delta(a,W)\sim A_D(z;X).
\]
The constants are uniform since the same $U$ and $C_0$ can be used for
all $z$ sufficiently close to $p$.
\end{proof}

\section{Necessity of the signature condition}\label{S:counterexample}

\begin{proposition}\label{P:one-negative-counterexample}
Let $D$ be a bounded domain in $\C^n$, $n\ge3$, and let $p\in\partial D$
be a $C^{3,1}$-smooth boundary point at which $\cL_p$ is indefinite
with exactly one negative eigenvalue. For $z_\delta=p-\delta\nu_p$
there are vectors $X_\delta\in\C^n$ such that $A_D(z_\delta;X_\delta)$
remains bounded whereas
\[
\kappa_D(z_\delta;X_\delta)\longrightarrow\infty
\quad\text{as }\delta\to0.
\]
\end{proposition}

\begin{proof}
At the fixed point $q=p$, using Lemma~\ref{L:normal}, we rescale the nonzero
eigendirections of $\cL_p$ and remove the harmonic cubic. This gives
\eqref{eq:model} and \eqref{eq:comparison} with $\Q_0=0$. Here
$\Q(w)=|w_-|^2-|w_+|^2$, with $w_-\in\C$ and $m_+\ge1$. Put $s=\delta^{1/4}$
and choose a unit vector $e\in\C^{m_+}$. Let
\[
 V_s=\left(\sqrt{\tfrac12-s},\sqrt{\tfrac12+s}\,e,0\right),
 \qquad W=\sqrt{s}\,V_s.
\]
Then $\Q(W)=-2s^2$.

Let $X_\delta$ be the vector mapped to $(0,W)$ by $d\Phi_p(z_\delta)$.
By \eqref{eq:comparison},
\[
 A_D(z_\delta;X_\delta)\sim B_\delta(0,W)=\sqrt s+4.
\]

Suppose that along a sequence $\delta\to0$ we have
$\kappa_D(z_\delta;X_\delta)\le K$ for some $K>0$. By \eqref{krdef}, for
each such $\delta$ there is an admissible disc of radius greater than
$1/(K+1)$. Restricting these discs to a common disc $r\D$, we may assume
that they all have derivative $X_\delta$ at $0$ and center $z_\delta$.
Since $D$ is bounded, Cauchy's estimates allow us to decrease $r$
independently of $\delta$ so that the images lie in the coordinate
neighborhood of $p$.

In the coordinates of Lemma~\ref{L:normal} write these discs as $(f,g)$.
The Taylor expansions are
\[
 f(t)=-\delta+a_2t^2+a_3t^3+O(t^4),\qquad
 g(t)=tW+b_2t^2+O(t^3),
\]
with uniform bounds on the coefficients and remainders. On $|t|=s$
we have $g(t)=O(s^{3/2})$, so $P(g(t))=O(s^{9/2})$. By \eqref{eq:model},
\[
 F(t):=\Q(g(t))+2\Ree P(g(t))-\Ree f(t)
       +C_0\big((\Ime f(t))^2+|g(t)|^4\big)>0.
\]
Let $\widehat F(k)$ denote the $k$-th Fourier coefficient of
$\theta\mapsto F(se^{i\theta})$. On this circle we have
\[
 \Q(g(t))=-2s^4+2s^{5/2}\Ree\big(\Q(b_2,V_s)t\big)
           +s^4\Q(b_2)+O(s^{9/2}).
\]
Since $\Ime f(t)=O(s^2)$ and $\Ree f$ has mean $-s^4$, it follows that
$\widehat F(0)=O(s^4)$. Positivity gives $|\widehat F(k)|\le\widehat F(0)$.
Using the first two Fourier coefficients we obtain
\[
 \widehat F(1)=s^{7/2}\Q(b_2,V_s)+O(s^4),\qquad
 \widehat F(2)=-\tfrac12s^2a_2+O(s^4).
\]
Hence $\Q(b_2,V_s)=O(\sqrt s)$ and $a_2=O(s^2)$. In particular,
$\Ime f(t)=O(s^3)$, so taking the mean again gives
\[
 0<\widehat F(0)=s^4\big(-1+\Q(b_2)\big)+O(s^{9/2}).
\]

Pass to a subsequence along which $b_2\to b$. Then
$\Q(b)\ge1$ and $\Q(b,V_0)=0$. The latter identity gives
$b_-=\langle b_+,e\rangle$, and hence $|b_-|\le|b_+|$. This contradicts
$\Q(b)\ge1$ and proves the proposition.
\end{proof}

\begin{proof}[Proof of Theorem~\ref{T:main}]
Theorem~\ref{T:lower} and Proposition~\ref{P:upper} give
\eqref{eq:mixed-two-sided} under the stated condition on $\cL_p$.
For necessity, suppose that the stated condition on $\cL_p$ fails.
If $\cL_p$ is indefinite with exactly one negative eigenvalue,
Proposition~\ref{P:one-negative-counterexample} rules out the upper
estimate. The only remaining possibility is $\cL_p\ge0$.

In this case a slight modification of Fu's argument
\cite[proof of Theorem~B]{Fu94} using \eqref{eq:C2model} gives, even
for a $C^2$-smooth boundary,
\[
 \lim_{\delta\to0^+}\delta^{3/4}
 \kappa_D(p-\delta\nu_p;\nu_p)=+\infty.
\]
Since $A_D(p-\delta\nu_p;\nu_p)=\delta^{-3/4}$, this completes the proof.
\end{proof}

\section{Examples}\label{S:examples}

\subsection{The number of positive Levi eigenvalues}\label{S:positive}
Consider the domain
\[
 D=\{z\in\D^4:\Ree z_1<|z_2|^2+|z_3|^2+2|z_4|^2\Ree z_4\}.
\]
The defining function in this inequality has Levi form
$-|X_2|^2-|X_3|^2-4(\Ree z_4)|X_4|^2$. Thus $\cL_0$ has two negative
eigenvalues and the number of positive eigenvalues varies near $0$.
For $p_\delta=-\delta e_1$ we have
\[
 A_D(p_\delta;e_4)=1,\qquad
 \kappa_D(p_\delta;e_4)\sim\delta^{-1/12}.
\]
Indeed, let $f\in\mathcal O(\D,D)$ with $f(0)=p_\delta$ and
$f'(0)=ae_4$, $a>0$. By Cauchy's estimates, $f(t)=p_\delta+ate_4+O(t^2)$
uniformly for $|t|\le1/2$. Hence, for $t=re^{i\theta}$, $0<r\le1/2$,
\[
 \Ree f_1(t)\le 2a^3r^3\cos\theta+Cr^4.
\]
Multiplying by $1-\cos\theta$ and averaging, we obtain
$a^3r^3\le\delta+Cr^4$, since $f_1'(0)=0$. Taking $r=\delta^{1/4}$
gives $a\lesssim\delta^{1/12}$. Conversely, the disc
$t\mapsto(-\delta,t^2,0,\tfrac12\delta^{1/12}t)$ maps $\D$ into $D$
since $\delta^{1/4}|t|^3\le(\delta+3|t|^4)/4$.

\subsection{Boundary graphs agreeing to infinite order}\label{S:flat}
For $1\le r\le n-2$ let
\[
 D_j=\left\{z\in\D^n:\Ree z_1<|z_2|^2-\sum_{k=3}^{r+2}|z_k|^2
 -\psi_j(z_3)\right\},\qquad j=1,2,
\]
where $\psi_1\equiv0$, $\psi_2(w)=e^{-1/|w|^2}$ for $w\ne0$ and
$\psi_2(0)=0$. The boundary graphs agree to infinite order at $0$,
where both Levi forms have one negative and $r$ positive eigenvalues.
For $p_\delta=-\delta e_1$ and $X=e_2+e_3$ we have
$A_{D_1}(p_\delta;X)=A_{D_2}(p_\delta;X)=\sqrt2$, yet
\[
 \kappa_{D_1}(p_\delta;X)=1,\qquad
 \kappa_{D_2}(p_\delta;X)\longrightarrow\infty
 \quad\text{as }\delta\to0^+.
\]
The equality follows from the disc $t\mapsto p_\delta+tX$, $t\in\D$,
and projection onto the second coordinate. If $\kappa_{D_2}(p_\delta;X)$
were bounded along a sequence $\delta\to0^+$, then by \eqref{krdef}
and Montel's theorem we would obtain a holomorphic map $f$ of a disc
about $0$ into $\overline{D_2}$ with $f(0)=0$ and $f'(0)=X$.
Since $f_2'(0)=1$, we may reparametrize locally so that $f_2(t)=t$.
Then
\[
 \Ree f_1(t)+|f_3(t)|^2+\psi_2(f_3(t))\le |t|^2.
\]
On every sufficiently small circle $|t|=s$, the first term has mean
zero and the second has mean at least $s^2$ since $f_3'(0)=1$.
This contradicts the strict positivity of the last term on the circle.

\subsection{Sharpness of the regularity assumption}\label{S:sharp}

For real $m>2$ consider the domains
\[
 \begin{aligned}
 D_{1,m}&=\{(z,w)\in\D^2:\Ree z<|w|^m\},\\
 D_{2,m}&=\{(z,w)\in\D^2:\Ree z<|w|^2-|w|^m\}.
 \end{aligned}
\]
Near the origin, each of the estimates
\[
 \kappa_{D_{1,m}}\gtrsim A_{D_{1,m}},\qquad
 \kappa_{D_{2,m}}\lesssim A_{D_{2,m}}
\]
holds if and only if $m\ge4$. For $m\ge4$ this follows from
Theorems~\ref{T:lower} and~\ref{T:main}, since both boundaries are
$C^{3,1}$-smooth near $0$ and $D_{2,m}$ is strongly pseudoconcave there.
Suppose that $2<m<4$.

\smallskip
\noindent\emph{The lower estimate.}
By Fu's example \cite[p.~1168, Remark]{Fu94}, with $2m$ replaced by $m$,
we have, for $p_\delta=(-\delta,0)$ and $X_\delta=(\delta^{1-1/m},1)$,
\[
 \kappa_{D_{1,m}}(p_\delta;X_\delta)\lesssim1,\qquad
 A_{D_{1,m}}(p_\delta;X_\delta)=1+\delta^{1/4-1/m}\longrightarrow\infty.
\]

\smallskip
\noindent\emph{The upper estimate.}
Put $p_s=(-2s^4,0)$ and $X_s=(4s^2,1)$. Since $\cL_0((0,1))=-1$,
the terms under the square root in \eqref{eq:general-target} cancel
and $A_{D_{2,m}}(p_s;X_s)=1$.
If $\kappa_{D_{2,m}}(p_s;X_s)$ were bounded along a sequence $s\to0^+$,
there would be discs $(f,g)$ in $D_{2,m}$ of fixed radius with
\[
 \begin{aligned}
 f(t)&=-2s^4+4s^2t+a_s t^2+b_s t^3+O(|t|^4),\\
 g(t)&=t+c_s t^2+O(|t|^3),
 \end{aligned}
\]
where the coefficients and remainders are uniformly bounded by Cauchy's
estimates. Evaluating $\Ree f<|g|^2$ at $t=s^2$ gives
$1+\Ree a_s\le Cs^2$. Averaging $\Ree f+|g|^m<|g|^2$ at $t=\pm is$
and using $|g(\pm is)|\ge s/2$, we obtain
\[
 (s/2)^m\le (1+\Ree a_s)s^2+O(s^4)\le C's^4,
\]
a contradiction. Taking $m=3+\alpha$ gives $C^{3,\alpha}$ counterexamples to
the respective estimates for every $0<\alpha<1$.

\section{The estimates for \texorpdfstring{$\kappa_D^{(2)}$}{kappa(2)}}
\label{kappatwo}

\begin{proposition}\label{prop:promised}
Let $D$ be a bounded domain in $\C^n$ and let $p\in\partial D$ be a $C^2$-smooth
boundary point at which the Levi form has at least one negative eigenvalue. We
have
\[
 \kappa_D^{(2)}(z;X)\lesssim\frac{|X_N|}{\sqrt{\delta_D(z)}}+|X_T|,
 \qquad z\in D\ \text{near}\ p,\ X\in\C^n.
\]
Consequently, \eqref{eq:other-invariant-metrics} also holds when
$F_D=\kappa_D^{(2)}$.
\end{proposition}

\begin{proof}
Put $q:=p_z$ and $\delta:=\delta_D(z)$. Choose local coordinates in
which $q=0$, $z=(-\delta,0)$ and the first coordinate is the complex
normal direction. After a quadratic change $\zeta\mapsto\zeta+P_2(w)$ in the
normal coordinate, as in the proof of Lemma~\ref{L:Taylor-normal}, the image of
$D$ is locally given by $\Ree\zeta<-\cL_q(w)+R_q(\Ime\zeta,w)$, where
\[
 R_q(y,w)=O\bigl(y^2+|y||w|\bigr)+o\bigl(|w|^2\bigr),
\]
and the estimates are uniform for $q$ near $p$. This change fixes
$(-\delta,0)$ and has differential equal to the identity there. Write
$X=(a,W)$ in these coordinates, and assume that $X\ne0$. Choose a unit
tangential vector $e$ such that $-\cL_q(e)\ge c_0>0$, uniformly for $q$
near $p$.

Put $T=M\left(|W|+\frac{|a|}{\sqrt\delta}\right)$ and
$X_\pm=\left(\frac a2,\frac W2\pm\frac{T}{\sqrt M}e\right)$, where $M$
is a sufficiently large constant. Then $X=X_++X_-$. Consider the discs
$\varphi_\pm(t)=(-\delta,0)+\frac{t}{T}X_\pm$, and write
$\varphi_\pm=(f_\pm,g_\pm)$. Since $|W|/T\le1/M$ and
$|a|/T\le\sqrt\delta/M$, we have
$g_\pm(t)=\frac{tW}{2T}\pm\frac{t}{\sqrt M}e$ and
$|\Ime f_\pm(t)|\le\frac{\sqrt\delta}{2M}|t|$. Hence, for $M$
sufficiently large and $\delta$ sufficiently small,
\[
 -\cL_q(g_\pm(t))+R_q(\Ime f_\pm(t),g_\pm(t))-\Ree f_\pm(t)
 \ge\delta-\frac{\sqrt\delta}{2M}|t|+\frac{c_0}{4M}|t|^2>0.
\]
These choices of $M$ and $\delta$ also ensure that the discs remain in
the coordinate neighborhood. Thus they lie in the image of $D$, and
$\kappa_D(z;X_\pm)\le T$. Consequently,
\[
 \kappa_D^{(2)}(z;X)\le\kappa_D(z;X_+)+\kappa_D(z;X_-)\lesssim T
 \sim\frac{|X_N|}{\sqrt{\delta_D(z)}}+|X_T|.
\]
The lower bound follows from
$\kappa_D^{(2)}\ge\widehat\kappa_D$ and
\cite[Proposition~1]{DNT}, where $\widehat\kappa_D$ is the Kobayashi--Buseman
pseudometric.
\end{proof}

\medskip
\noindent\textbf{Declaration of AI use.}
The proofs in this paper were developed with the assistance of ChatGPT
(OpenAI), and proofread partly by Claude, partly by the human authors. The authors take full responsibility for all mathematical content.

\end{document}